\documentclass[11pt,a4paper]{amsart}
\usepackage[T1]{fontenc}
\usepackage{lmodern,amsmath,amssymb,amsthm,mathtools}
\usepackage{geometry,microtype,xcolor,enumitem,needspace,hyperref}
\allowdisplaybreaks[2]
\ifdefined\pdftexversion
  \DeclareMicrotypeSet[expansion]{latin}{encoding=T1,family=lmr}
  \UseMicrotypeSet[expansion]{latin}
\fi
\definecolor{RevisionBlue}{rgb}{0.02,0.20,0.65}
\hypersetup{colorlinks=true,linkcolor=RevisionBlue,citecolor=RevisionBlue,
urlcolor=RevisionBlue,pdftitle={A Curvature Gap for Complete Immersed Self-shrinking Hypersurfaces},
pdfauthor={Fagui Li and Yuhang Zhao}}
\numberwithin{equation}{section}
\newtheorem{theorem}{Theorem}[section]
\newtheorem{classification}{Theorem}

\newtheorem{proposition}[theorem]{Proposition}
\newtheorem{lemma}[theorem]{Lemma}
\theoremstyle{definition}
\newtheorem{remark}[theorem]{Remark}
\theoremstyle{plain}
\newtheorem{problem}{Problem}[section]
\newcommand{\R}{\mathbb R}
\newcommand{\cL}{\mathcal L}
\newcommand{\HH}{\mathbf H}
\newcommand{\Ric}{\operatorname{Ric}}
\newcommand{\tr}{\operatorname{tr}}
\newcommand{\Hess}{\operatorname{Hess}}

\title[A curvature gap for immersed self-shrinkers]{A Curvature Gap for Complete Immersed\\ Self-shrinking Hypersurfaces}
\date{December 28, 2026}
\author[F. G. Li]{Fagui Li}
\address{Frontier Interdisciplinary Domain, Beijing Institute of Technology, Zhuhai, Guangdong 519088, P. R. China}
\email{lifagui@bitzh.edu.cn}

\author[Y. H. Zhao]{Yuhang Zhao${}^{*}$}
\address{School of Mathematics and Statistics, Hainan University, Haikou, China}
\email{yuhangzhao@hainanu.edu.cn}
\thanks{F. G. Li is partially supported by NSFC (Nos.  12501061),
the Guangdong Provincial Association for Science and Technology Youth Talent
Support Program (No. SKXRC2026424), and the Research Start-up Funding of
Beijing Institute of Technology (No. 5640011253301). Y. H. Zhao is supported by a start-up grant from Hainan University (No. XJ2600004145).}

\thanks{${}^{*}$ Corresponding author.}

\begin{document}
\begin{abstract}
Motivated by our recent work~\cite[Problems~4.1 and~4.2]{lizhao2026rigidity},
we classify complete immersed self-shrinking hypersurfaces of dimension
$n\ge1$ with $S=|h|^2\le1+\frac{4}{23n+30}$, answering Problem~4.1.
We require neither a lower bound on $S$ nor polynomial volume growth
(cf.~\cite{ding2014rigidity,leixuxu,xuxu}). This extends the
codimension-one classification for $S\le1$~\cite{cao2013gap,lizhao2026complete}
and improves the second author's general gap bound~\cite{zhao2025gap}
for closed hypersurfaces of dimension $n\ge2$.
Moreover, Lee and Wang's Lagrangian self-shrinkers~\cite{leewang}
yield properly immersed counterexamples to Problem~4.2 in codimension
two for every $n\ge2$.
\end{abstract}
\maketitle

\linespread{1.075}\selectfont
\setlength{\parskip}{3.8pt plus 1.5pt minus 0.7pt}
\setlength{\jot}{4.5pt}
\setlength{\abovedisplayskip}{10pt plus 3pt minus 1.5pt}
\setlength{\belowdisplayskip}{10pt plus 3pt minus 1.5pt}
\setlength{\abovedisplayshortskip}{7pt plus 2pt minus 1pt}
\setlength{\belowdisplayshortskip}{10pt plus 3pt minus 1.5pt}
\flushbottom
\clubpenalty=10000
\widowpenalty=10000
\displaywidowpenalty=10000

\section{Introduction}

Self-shrinkers generate homothetically shrinking solutions of the mean
curvature flow and model its singularities \cite{huisken1990asymptotic}.
A smooth immersion $X\colon M^n\to\R^{n+p}$ is a self-shrinker if
\begin{equation}\label{eq:shrinker}
    \HH=-X^\perp.
\end{equation}
Here, $h$ denotes the second fundamental form, $\HH=\tr_g h$ the mean
curvature vector, and $X^\perp$ the normal component of $X$.
We assume that $M$ is connected and without boundary, with the induced metric $g$.

Write $S=|h|^2$. We have $S\equiv0$ on linear planes and $S\equiv1$ on
the generalized round cylinders $\mathbb S^k(\sqrt{k})\times\R^{n-k}$,
$1\le k\le n$. For a hypersurface with local unit normal $N$,
we write $\HH=HN$. Then \eqref{eq:shrinker} becomes
\begin{equation}\label{eq:scalar}
   H=-\langle X,N\rangle.
\end{equation}

Under polynomial volume growth, Le and \v{S}e\v{s}um \cite{lesesum}
proved flatness for complete embedded self-shrinking hypersurfaces
with $S<1$. Cao and Li \cite{cao2013gap} classified complete immersed
self-shrinkers with $S\le1$ in arbitrary codimension under the same
growth assumption and conjectured that it could be removed.
Without this assumption, Cheng and Peng \cite{chengpeng} proved
flatness for $\sup_M S<1$. For $S\le1$, we proved that $X$ is an
isometry onto a linear plane or a Riemannian covering of a generalized
round cylinder \cite{lizhao2026complete}.

How far can one raise the upper bound on $S$? For closed self-shrinkers
of dimension $n\ge2$ in arbitrary codimension, the second author
\cite[Theorem~1.1]{zhao2025gap} proved that $S\le1+\frac{1}{10\pi(n+2)}$
forces the image to be a round sphere. In codimension one, we improve
this general gap to $\frac{4}{23n+30}$. For closed surfaces in $\R^3$,
$S<3/2$ already suffices \cite[Lemma~2.1]{zhao2025gap}.

For complete self-shrinking hypersurfaces with constant $S$, the problem
parallels Chern's conjecture for minimal hypersurfaces in spheres
\cite{ding2011chern,peng1983minimal,xuxu}. Cheng and Wei \cite{chengwei}
proved that $S\le10/7$ implies $S\in\{0,1\}$ under polynomial volume
growth. P.~Cheng and T.~Li \cite{chengli} removed the growth assumption.
No upper bound is needed in dimension two \cite{ding2014rigidity,chengogata}
or three \cite{guanzhao,fuyang}. See also \cite{clwscalar,clwcubic}.
Without assuming that $S$ is constant, Ding and Xin \cite{ding2014rigidity}
proved that $1\le S\le1+\delta$ with $\delta=11/500$ forces $S\equiv1$
for complete proper immersions. Under polynomial volume growth, Xu and Xu
\cite{xuxu} and Lei, Xu, and Xu \cite{leixuxu} increased $\delta$ to
$1/21$ and $1/18$, respectively. For $n\ge2$, Cheng, Li, and Wei
\cite[Theorem~1.2]{clwpositive} replaced the growth assumption in the
latter result by an explicit positive lower bound on scalar curvature.

Can one drop the lower bound $S\ge1$? For complete embedded
self-shrinking hypersurfaces, Guang \cite{guang} obtained an implicit
gap depending on $n$ and an entropy bound.
For a properly immersed two-sided self-shrinking hypersurface, let
$\lambda_\rho$ denote the spectral gap for $\rho\,d\mu$, where
$\rho=e^{-|X|^2/2}$. In \cite[Theorem~1.1]{lizhao2026rigidity}, we proved that
\[
    \lambda_\rho>0,\qquad S<1+\lambda_\rho
\]
force the image to be a linear hyperplane or a generalized round cylinder.
For proper embeddings, $\lambda_\rho\ge1/2$ by Ding and Xin
\cite{dingxinvolume} in the closed case and Brendle and Tsiamis
\cite{bt} in general. This gives rigidity for $S<3/2$ in all dimensions.
In dimension two, we also proved rigidity for $S\le3/2$
\cite[Theorems~1.2 and~1.3]{lizhao2026rigidity}.

For immersions, a third possibility arises. There is a sequence of
non-round closed Abresch--Langer curves
\cite{abresch1986normalized,mantegazza2011lecture} whose curvatures $\kappa$ satisfy
\[
   \min\kappa^2<1<\max\kappa^2,\qquad \max\kappa^2\longrightarrow1.
\]
Their products with $\R^{n-1}$ have $S=\kappa^2$. Thus no upper bound
$S\le1+\delta$ with $\delta>0$ forces $S$ to be constant, even for
proper immersions.

A complete self-shrinker of finite entropy is a generalized round
cylinder if, in a sufficiently large ball about the origin, it is a
sufficiently small $C^{2,\alpha}$ normal graph over such a cylinder.
Colding, Ilmanen, and Minicozzi~\cite{cim2015} proved this in
codimension one, and Colding and Minicozzi~\cite{cm2020} extended it
to arbitrary codimension. With $S$ globally bounded, Zhu~\cite{zhu2025}
proved the analogous result for cylinders over closed Abresch--Langer curves.

Can one classify self-shrinking hypersurfaces under an upper bound on $S$ alone?
For mean convex
self-shrinkers, Huisken \cite{huisken1990asymptotic,huisken1993hypersurfaces}
treated the closed case and the noncompact case with bounded $S$ for
$n\ge2$. The argument of Colding and Minicozzi
\cite[\S10]{colding2012generic}, together with the curve classification
\cite{abresch1986normalized}, gives the following result for immersions.

\begin{classification}\label{class:immersed}
Let $X\colon M^n\to\R^{n+1}$ be a complete two-sided immersed
self-shrinker with polynomial volume growth. If $H\ge0$, then, up to
an orthogonal transformation of $\R^{n+1}$, exactly one of the following holds.
\begin{enumerate}[label=\textup{(\roman*)},itemsep=4pt]
\item $S\equiv0$ and $X(M)=\R^n\subset\R^{n+1}$.
\item $S\equiv1$ and $X(M)=\mathbb S^k(\sqrt{k})\times\R^{n-k}$
      for some $1\le k\le n$.
\item $S$ is nonconstant and $X(M)=\operatorname{Im}(\gamma)\times\R^{n-1}$,
      where $\gamma$ is a non-round closed Abresch--Langer curve.
\end{enumerate}
\end{classification}

In \cite[Problem~4.1]{lizhao2026rigidity}, we asked whether, for each
$n\ge2$, there exists $c(n)>0$ such that every complete properly immersed
self-shrinking hypersurface with $S<1+c(n)$ has one of the three images
in Theorem~\ref{class:immersed}.

For complete self-shrinkers, properness is equivalent to polynomial
volume growth (Ding and Xin \cite[Theorem~1.1]{dingxinvolume} and
Cheng and Zhou \cite[Theorem~4.1]{chengzhou}). To include nonproper
immersions, we use Smoczyk's splitting theorem \cite[Theorem~1.2]{smoczyk}.

\Needspace*{10\baselineskip}
\begin{classification}\label{class:split}
Let $X\colon M^n\to\R^{n+p}$ be a complete immersed self-shrinker
with $|\HH|>0$ and parallel principal normal $\HH/|\HH|$.
Suppose that $\sup_M|\nabla^m h|<\infty$ for every integer $m\ge0$.
Then, up to an orthogonal transformation of $\R^{n+p}$, exactly
one of the following holds.
\begin{enumerate}[label=\textup{(\roman*)},itemsep=4pt]
\item $|\HH|^2\equiv k$ and $X(M)=\operatorname{Im}(Y)\times\R^{n-k}$
      for some $1\le k\le n$, where $Y$ is a minimal immersion of a
      complete $k$-manifold into $\mathbb S^{k+p-1}(\sqrt{k})$.
\item $|\HH|$ is nonconstant and $X(M)=\operatorname{Im}(\gamma)\times\R^{n-1}$,
      where $\gamma$ is a complete self-shrinking plane curve.
\end{enumerate}
Up to an isometry of the domain, $X=Y\times\mathrm{id}_{\R^{n-k}}$
in \textup{(i)} and $X=\gamma\times\mathrm{id}_{\R^{n-1}}$ in \textup{(ii)}.
\end{classification}

We answer Problem~4.1 in \cite{lizhao2026rigidity} even for nonproper immersions. Throughout, we may
assume that the hypersurface is two-sided, since we can pass to its
orientation double cover.

\begin{theorem}\label{thm:main}
Let $X\colon M^n\to\R^{n+1}$ be a complete immersed self-shrinker
of dimension $n\ge1$. Suppose that
\begin{equation}\label{eq:gap}
    S=|h|^2\le1+\frac{4}{23n+30}.
\end{equation}
Then, up to an orthogonal transformation of $\R^{n+1}$, exactly one
of the following holds.
\begin{enumerate}[label=\textup{(\roman*)},itemsep=4pt]
\item $S\equiv0$ and $X(M)=\R^n\subset\R^{n+1}$.
\item $S\equiv1$ and $X(M)=\mathbb S^k(\sqrt{k})\times\R^{n-k}$
      for some $1\le k\le n$.
\item $S$ is nonconstant and $X(M)=\operatorname{Im}(\gamma)\times\R^{n-1}$,
      where $\gamma$ is a complete self-shrinking plane curve.
\end{enumerate}
\end{theorem}

In \textup{(i)} and \textup{(ii)}, $X$ is a Riemannian covering of
its image. Only the cylinder with $k=1$ admits nontrivial coverings,
either finite-sheeted or universal. If $M$ is closed and $n\ge2$,
then $X$ is an isometry onto $\mathbb S^n(\sqrt n)$.

In \textup{(iii)}, $X=\gamma\times\mathrm{id}_{\R^{n-1}}$ up to an
isometry of the domain. The curve need not be closed. If $X$ is proper,
then $\gamma$ is closed and covers a non-round Abresch--Langer curve
\cite{abresch1986normalized}. For $n=1$, the classification holds
without \eqref{eq:gap} by Halld\'orsson \cite{halldorsson}.

If $S\ge1$, only \textup{(ii)} remains. Indeed, in \textup{(iii)},
parametrize $\gamma$ by arclength on $\R$, passing to the universal
cover if necessary. Since $\gamma''=-\gamma^\perp$, we have
\[
 \frac{1}{2}(|\gamma|^2)''=1+\langle\gamma,\gamma''\rangle
                    =1-\kappa^2=1-S\le0.
\]
Thus $|\gamma|^2$ is constant by concavity and nonnegativity, so $S\equiv1$, contrary to \textup{(iii)}.

The gap in \eqref{eq:gap} tends to zero as $n\to\infty$ (cf.~\cite[Remark~4]{zhao2025gap}).

\begin{problem}\label{prob:absolute}
Does there exist an explicit absolute constant $\delta>0$ such that
Theorem~\ref{thm:main} holds with \eqref{eq:gap} replaced by $S\le1+\delta$
for all $n\ge1$?
\end{problem}

For $n\ge2$, the key step is to show that one zero of $\HH$ forces
$\HH\equiv0$. The estimate for $\nabla|X|^2$ in
\cite[Theorem~1.2]{zhao2025gap} involves $\max_M|X|^2$.
Here $|X|$ may be unbounded, but $H^2\le nS$. We therefore estimate
$\nabla H$ in terms of $H$.

\begin{theorem}\label{thm:gradient}
Let $X\colon M^n\to\R^{n+1}$ be a complete immersed self-shrinker
of dimension $n\ge2$. Suppose that \eqref{eq:gap} holds.
Then, for any choice of local unit normal, we have
\begin{equation}\label{eq:gradient}
    |\nabla H|^2\le\left(\frac{4}{3}-\frac{4}{23n+30}-S\right)H^2.
\end{equation}
\end{theorem}

\Needspace*{8\baselineskip}
\noindent\textbf{Outline of the proof.}
To avoid dividing by $H$, we consider
\[
                  F=\frac{|\nabla H|^2-cH^2}{w}.
\]
Using the identities in Section~\ref{sec:preliminaries}, we compute
$\cL F$ for general $c,w>0$ in Section~\ref{sec:mainproof}. We then
take $c$ to be the coefficient of $H^2$ in \eqref{eq:gradient}.
Since $w$ does not affect the sign of $F$, we can choose it so that
the maximum principle rules out $\sup_M F>0$.

On $\{F>0\}$, we have $|\nabla H|>0$ even where $H=0$.
In Section~\ref{sec:reduction}, we use this fact to control the mixed
terms and reduce the choice of $w$ to a differential inequality for
$V=-w^2/c$. In Section~\ref{sec:construction}, we subtract a quadratic
in $1-S$ from $|\nabla h|^2$ to cancel the $|\nabla S|^2$ term in the
estimate for $\cL V$. A second application of the maximum principle
gives $\sup_M V<0$, keeping $w$ away from zero. We then verify the
inequality using both trace estimates in Lemma~\ref{lem:traces}.

\begin{remark}\label{rem:codimension}
The hypersurface assumption is essential in Theorem~\ref{thm:main}
and Problem~\ref{prob:absolute}. In Appendix~\ref{app:examples}, we
rescale Lee and Wang's Lagrangian self-shrinkers
\cite[Proposition~2.1]{leewang} with parameters $(m,1)$, $m\ge2$, and obtain
\[
      K<0,\qquad \max S=1+\frac{m+3}{m(m-1)}\longrightarrow1
                \quad\text{as }m\to\infty.
\]
Here, $K$ is the Gauss curvature. Taking products with $\R^{n-2}$
gives counterexamples to \cite[Problem~4.2]{lizhao2026rigidity}
for all $n\ge2$ (Proposition~\ref{prop:examples}).
\end{remark}

\medskip
\noindent\textbf{Acknowledgements.}
The authors thank Professor Yalong Shi for his help.

\section{Geometric identities and preliminary estimates}\label{sec:preliminaries}

\subsection{Notation and basic identities}

Let $X\colon M^n\to\R^{n+1}$ be a hypersurface with unit normal $N$.
We identify tangent vectors with their images under $dX$ and denote
the Euclidean and induced Levi-Civita connections by $\bar\nabla$
and $\nabla$, respectively. For tangent vector fields $v,w$,
the shape operator $A$ and the scalar second fundamental form $h$ satisfy
\[
    Av=-\bar\nabla_vN,\qquad
    h(v,w)=\langle\bar\nabla_vw,N\rangle=\langle Av,w\rangle.
\]
Here we identify the normal-valued second fundamental form with its
component along $N$. Thus $H=\tr_g h$ and $S=|h|^2$.

In a local orthonormal frame $\{e_i\}_{i=1}^n$, put $h_{ij}=h(e_i,e_j)$.
After a comma, the indices give the order of covariant differentiation. Thus
\[
   h_{ij,k}=(\nabla_{e_k}h)(e_i,e_j),\qquad
   h_{ij,kl}=(\nabla_{e_l}\nabla h)(e_i,e_j,e_k).
\]
By Codazzi, both arrays are symmetric in their first three indices.
For a function or tensor $u$, set
\[
    \Delta u=\tr_g\nabla^2 u,\qquad \cL u=\Delta u-\nabla_{X^\top}u,
\]
where $X^\top$ is the tangential part of $X$. For functions, $\Hess u=\nabla^2u$.

On a self-shrinker, \eqref{eq:scalar} gives $X=X^\top-HN$.
Differentiating along $v$ yields
\[
   v=\nabla_v X^\top-H\bar\nabla_vN+
                        \big(h(v,X^\top)-v(H)\big)N.
\]
Comparing tangential and normal components, we obtain
\begin{equation}\label{eq:df}
  \langle\nabla_v X^\top,w\rangle=\langle v,w\rangle-Hh(v,w),
     \qquad v(H)=h(v,X^\top).
\end{equation}
By the Gauss equation,
\[
  \Ric(v,v)=Hh(v,v)-|h(v,\cdot)|^2,\qquad
  |h(v,\cdot)|^2=\sum_i h(v,e_i)^2.
\]
Combining this with \eqref{eq:df} for $w=v$, we get
$\Ric(v,v)+\langle\nabla_vX^\top,v\rangle=|v|^2-|h(v,\cdot)|^2$.
Since $X^\top=\nabla(|X|^2/2)$, the drift Bochner formula becomes
\begin{equation}\label{eq:bochner}
   \frac{1}{2}\cL|\nabla u|^2
     =|\Hess u|^2+\langle\nabla\cL u,\nabla u\rangle
                    +|\nabla u|^2-|h(\nabla u,\cdot)|^2.
\end{equation}

Choose the frame so that $\nabla e_i=0$ at the point. Differentiating
$e_i(H)=h(e_i,X^\top)$ and using \eqref{eq:df} and Codazzi gives
\begin{equation}\label{eq:hessH}
\begin{aligned}
   (\Hess H)_{ij}
     &=(\nabla_{e_j}h)(e_i,X^\top)+h(e_i,\nabla_{e_j}X^\top)\\
     &=\sum_k h_{ik,j}\langle X,e_k\rangle
                                +\sum_k h_{ik}(\delta_{jk}-Hh_{jk})\\
     &=(\nabla_{X^\top}h)_{ij}+h_{ij}-H\sum_k h_{ik}h_{kj}.
\end{aligned}
\end{equation}
Simons' identity for a Euclidean hypersurface reads
\begin{equation}\label{eq:simonsH}
   (\Delta h)_{ij}=(\Hess H)_{ij}+H\sum_k h_{ik}h_{kj}-Sh_{ij}.
\end{equation}
Substitution of \eqref{eq:hessH} gives $\cL h=(1-S)h$. Taking the
trace and using $\cL S/2=\langle\cL h,h\rangle+|\nabla h|^2$ yields
\begin{equation}\label{eq:simons}
    \cL H=(1-S)H,\qquad
    \frac{1}{2}\cL S=|\nabla h|^2+S(1-S).
\end{equation}

\subsection{Two trace estimates}

\begin{lemma}\label{lem:traces}
On any hypersurface in $\R^{n+1}$, we have
\begin{equation}\label{eq:traceseq}
\begin{aligned}
   |\nabla H|^2&\le\frac{n+2}{3}|\nabla h|^2,\\
   S^{3/2}&\le S|H|+\sqrt{\frac{2n}{3}}\,|\nabla^2 h|.
\end{aligned}
\end{equation}
\end{lemma}

\begin{proof}
For $i\ne k$, the three entries $h_{ii,k}$, $h_{ik,i}$ and $h_{ki,i}$
are equal by Codazzi. To account for their multiplicity, we write
\[
  e_k(H)=\sum_i h_{ii,k}=h_{kk,k}+\sum_{i\ne k}\frac{1}{\sqrt3}\,
                                      \big(\sqrt3\,h_{ii,k}\big).
\]
Cauchy--Schwarz gives
\[
 \big(e_k(H)\big)^2
    \le\left(1+\sum_{i\ne k}\frac{1}{3}\right)
          \left(h_{kk,k}^2+3\sum_{i\ne k}h_{ii,k}^2\right).
\]
The first factor is $(n+2)/3$. Each $3h_{ii,k}^2$ accounts for
three distinct entries of $\nabla h$. Summing over $k$ gives
\[
\begin{aligned}
 \frac{3}{n+2}|\nabla H|^2
 &\le\sum_k h_{kk,k}^2+
       \sum_{i\ne k}\big(h_{ii,k}^2+h_{ik,i}^2+h_{ki,i}^2\big)\\
 &\le\sum_{i,j,k}h_{ij,k}^2=|\nabla h|^2.
\end{aligned}
\]

For the second estimate, choose a principal frame at the point, with
$h_{ij}=\kappa_i\delta_{ij}$. Since $(\Delta h)_{ii}=\sum_j h_{ii,jj}$
and $(\Hess H)_{ii}=\sum_j h_{jj,ii}$, the $ii$-component of
\eqref{eq:simonsH} gives
\[
   H\kappa_i^2-S\kappa_i=\sum_j(h_{ii,jj}-h_{jj,ii}).
\]
Multiply by $\kappa_i$ and sum over $i$. Interchanging $i$ and $j$
in the second sum, we obtain
\[
\begin{aligned}
 H\sum_i\kappa_i^3-S^2
   &=\sum_{i,j}\kappa_i h_{ii,jj}-\sum_{i,j}\kappa_j h_{ii,jj}\\
   &=\sum_{i\ne j}(\kappa_i-\kappa_j)h_{ii,jj}.
\end{aligned}
\]
For $i\ne j$, Codazzi gives $h_{ii,jj}=h_{ij,ij}=h_{ji,ij}$.
In each entry, $i$ is the repeated index among the first three and
$j$ is the last index. Thus no entry is counted twice, and
\[
  3\sum_{i\ne j}h_{ii,jj}^2
   =\sum_{i\ne j}\big(h_{ii,jj}^2+h_{ij,ij}^2+h_{ji,ij}^2\big)
   \le|\nabla^2 h|^2.
\]
Also,
\[
 \sum_{i,j}(\kappa_i-\kappa_j)^2
   =2n\sum_i\kappa_i^2-2\left(\sum_i\kappa_i\right)^2
   =2(nS-H^2).
\]
Using $\sum_i|\kappa_i|^3\le\sqrt S\sum_i\kappa_i^2=S^{3/2}$ and
applying Cauchy--Schwarz to the sum over $i\ne j$, we find
\[
\begin{aligned}
 S^2&\le |H|S^{3/2}+
     \left(\sum_{i\ne j}(\kappa_i-\kappa_j)^2\right)^{1/2}
     \left(\sum_{i\ne j}h_{ii,jj}^2\right)^{1/2}\\
    &\le |H|S^{3/2}+\sqrt{\frac{2}{3}(nS-H^2)}\,|\nabla^2 h|.
\end{aligned}
\]
For $S>0$, use $nS-H^2\le nS$ and divide by $\sqrt S$.
For $S=0$, the estimate is immediate.
\end{proof}

\subsection{Derivative bounds and the maximum principle}

\begin{lemma}\label{lem:derivatives}
On a complete immersed self-shrinking hypersurface with bounded $S$,
\[
  \sup_M|\nabla^m h|<\infty\qquad\text{for every integer }m\ge0.
\]
\end{lemma}

\begin{proof}
Up to reparametrization, $X_t=\sqrt{1-2t}\,X$, $-1\le t\le0$, is a
complete mean curvature flow with $\sup_M|h_t|\le\sup_M|h|$.
We use the interior estimates of Ecker and Huisken
\cite[Theorem~3.7]{eckerhuisken} in the intrinsic form of Chen and Yin
\cite[Theorem~3.2]{chenyin}. Applied on balls of radius two in the
initial metric, they give uniform bounds at $t=0$ on the concentric
unit balls.
\end{proof}

\begin{theorem}[{Cheng--Peng \cite[Theorem~3.1]{chengpeng}}]\label{thm:CP}
Let $X\colon M^n\to\R^{n+p}$ be a complete self-shrinker with Ricci
curvature bounded below. If $u\in C^2(M)$ is bounded above, then for
each integer $j\ge1$ there exists $p_j\in M$ such that
\begin{equation}\label{eq:omori}
   u(p_j)>\sup_M u-\frac{1}{j},\qquad
   |\nabla u|(p_j)\le\frac{1}{j},\qquad
   \cL u(p_j)\le\frac{1}{j}.
\end{equation}
\end{theorem}

On a hypersurface, the Gauss equation gives, for any unit tangent vector $v$,
\[
   \Ric(v,v)\ge-|H|\sqrt S-S\ge-(1+\sqrt n)S.
\]
Thus \eqref{eq:gap} gives the Ricci lower bound in both applications.

\section{Proofs of the main results}\label{sec:mainproof}

We first prove Theorem~\ref{thm:gradient} and then deduce
Theorem~\ref{thm:main}. Assume $n\ge2$ and \eqref{eq:gap}. Put
$a=4/(23n+30)$ and $q=1-S$. For smooth positive functions $c,w$, set
\begin{equation}\label{eq:test}
        F=\frac{|\nabla H|^2-cH^2}{w}.
\end{equation}
For $c=4/3-a-S$, the estimate \eqref{eq:gradient} is equivalent to $F\le0$.
Since $w$ does not affect the sign of $F$, we seek $w$ and constants
$C,\varepsilon>0$ such that
\begin{equation}\label{eq:target}
    \sup_M F<\infty,\qquad
    \cL F+C|\nabla F|\ge\varepsilon F\quad\text{on }\{F>0\}.
\end{equation}
In Section~\ref{sub:maximum}, we use these bounds to rule out $\sup_M F>0$ by the maximum principle.

\subsection{The equation for the quotient}

We first leave $c$ and $w$ free. By \eqref{eq:bochner} and $\cL H=qH$,
\[
\begin{aligned}
   \frac{1}{2}\cL|\nabla H|^2
     &=|\Hess H|^2+\langle\nabla(qH),\nabla H\rangle
         +|\nabla H|^2-|h(\nabla H,\cdot)|^2\\
     &=|\Hess H|^2+H\langle\nabla q,\nabla H\rangle\\
     &\quad +(1+q)|\nabla H|^2-|h(\nabla H,\cdot)|^2.
\end{aligned}
\]
For the other term in $wF$, the product rule gives
\[
\begin{aligned}
 \frac{1}{2}\cL(cH^2)
   &=\frac{c}{2}\cL(H^2)+\frac{H^2}{2}\cL c+\langle\nabla c,\nabla(H^2)\rangle\\
   &=c\big(|\nabla H|^2+qH^2\big)+\frac{H^2}{2}\cL c
       +2H\langle\nabla c,\nabla H\rangle.
\end{aligned}
\]
By \eqref{eq:test}, the difference of the two left-hand sides is
\[
     \frac{1}{2}\cL(wF)=\frac{w}{2}\cL F+\langle\nabla w,\nabla F\rangle
                      +\frac{F}{2}\cL w.
\]
On the right, write $1+q=2q+S$ and group $S|\nabla H|^2$ with
$-|h(\nabla H,\cdot)|^2$. In the remaining terms, use \eqref{eq:test} to get
\[
\begin{aligned}
 (2q-c)|\nabla H|^2-cqH^2
   &=(2q-c)(wF+cH^2)-cqH^2\\
   &=(2q-c)wF+(cq-c^2)H^2.
\end{aligned}
\]
Combining the mixed terms and moving $F\cL w/2$ to the right, we obtain
\begin{equation}\label{eq:general}
\begin{aligned}
 &\frac{w}{2}\cL F+\langle\nabla w,\nabla F\rangle\\
 &\quad=\left((2q-c)w-\frac{1}{2}\cL w\right)F\\
 &\qquad+|\Hess H|^2-c^2H^2+H\langle\nabla q-2\nabla c,\nabla H\rangle\\
 &\qquad+S|\nabla H|^2-|h(\nabla H,\cdot)|^2+\left(cq-\frac{1}{2}\cL c\right)H^2.
\end{aligned}
\end{equation}
We now fix $c$ as in \eqref{eq:gradient}. This makes $\nabla c=\nabla q$ and
reduces the mixed term to $-H\langle\nabla c,\nabla H\rangle$.
When we complete the square in Section~\ref{sub:finishF}, we will use
\[
    c=q+\frac{1}{3}-a=\frac{4}{3}-a-S,\qquad 4q-3c=q-1+3a=3a-S.
\]
Since $n\ge2$ and $S\le1+a$, we have $a\le1/19$, $-a\le q\le1$
and $c\ge1/3-2a>0$.

\subsection{Reduction to two estimates}

In Section~\ref{sec:reduction}, we prove Proposition~\ref{prop:comparison} by estimating
the last two lines of \eqref{eq:general} on $\{F>0\}$. The last line is nonnegative
by Lemma~\ref{lem:curvature}. For the third line, we differentiate $wF/c$ to obtain
\begin{equation}\label{eq:pair}
\begin{aligned}
 w\nabla F+wF\nabla\log\frac{w}{c}
   &=c\nabla\left(\frac{|\nabla H|^2}{c}-H^2\right)\\
   &=\nabla|\nabla H|^2-\frac{|\nabla H|^2}{c}\nabla c-2cH\nabla H.
\end{aligned}
\end{equation}
As $|\nabla H|>0$, we pair \eqref{eq:pair} with $cH\nabla H/|\nabla H|^2$ in
Lemma~\ref{lem:mixed}. This gives $-H\langle\nabla c,\nabla H\rangle$ and a term
in $|\nabla\log(w/c)|$. To absorb the latter, we set $V=-w^2/c$ and use
\begin{equation}\label{eq:lw}
  -\frac{\cL w}{w}
    =-\frac{\cL c}{2c}+\frac{\cL V}{2(-V)}
             +\left|\nabla\log\frac{w}{c}\right|^2.
\end{equation}
In Section~\ref{sub:finishF}, we prove \eqref{eq:lw} and complete the square to obtain \eqref{eq:comparison}.

\begin{proposition}\label{prop:comparison}
Let $V$ be smooth with $\sup_M V<0$ and $|\nabla V|$ bounded.
For $w=\sqrt{-cV}$, there is a constant $C>0$ such that
\begin{equation}\label{eq:comparison}
 \cL F+C|\nabla F|\ge\frac{F}{-V}
  \left[\frac{1}{2}\cL V-\left(3a-S+\frac{qS}{c}\right)V\right]
       \quad\text{on }\{F>0\}.
\end{equation}
\end{proposition}

In Section~\ref{sec:construction}, we construct the function $V$ of Proposition~\ref{prop:construction}.
Lemmas~\ref{lem:upper} and~\ref{lem:negativeV} give $\sup_M V<0$, keeping $w$ away from zero.
In Sections~\ref{sub:bracket}--\ref{sub:left}, we bound the bracket in \eqref{eq:comparison}
from below by a positive constant on $\{F>0\}=\{|\nabla H|^2>cH^2\}$.

\begin{proposition}\label{prop:construction}
There exists a bounded smooth function $V$ with bounded gradient
and $\sup_M V<0$ such that, for some $\delta>0$,
\begin{equation}\label{eq:construction}
    \frac{1}{2}\cL V-\left(3a-S+\frac{qS}{c}\right)V\ge\delta
              \qquad\text{on }\{|\nabla H|^2>cH^2\}.
\end{equation}
\end{proposition}

\subsection{The maximum principle for \texorpdfstring{$F$}{F}}\label{sub:maximum}

\begin{proof}[Proof of Theorem~\ref{thm:gradient}]
Take $V$ from Proposition~\ref{prop:construction}. Since $-V\ge-\sup_M V>0$
and $c\ge1/3-2a$, $w=\sqrt{-cV}$ is bounded away from zero.
Lemmas~\ref{lem:traces} and~\ref{lem:derivatives} give
\[
     F\le\frac{|\nabla H|^2}{w}\le\frac{n+2}{3w}|\nabla h|^2,
          \qquad \sup_M F<\infty.
\]
On $\{F>0\}$, we insert \eqref{eq:construction} into \eqref{eq:comparison}. Since $0<-V\le\sup_M|V|$, we obtain
\begin{equation}\label{eq:aim}
    \cL F+C|\nabla F|\ge\frac{\delta F}{-V}
        \ge\frac{\delta}{\sup_M|V|}F.
\end{equation}
Thus \eqref{eq:target} holds with $\varepsilon=\delta/\sup_M|V|$.
If $\sup_M F>0$, \eqref{eq:omori} gives points $p_j\in M$ with
\[
  F(p_j)>\sup_M F-\frac{1}{j},\qquad
  |\nabla F|(p_j)\le\frac{1}{j},\qquad \cL F(p_j)\le\frac{1}{j}.
\]
For $1/j<\sup_M F$, we have $F(p_j)>0$, so \eqref{eq:aim} applies at $p_j$ and gives
\[
 \varepsilon F(p_j)
       \le\cL F(p_j)+C|\nabla F|(p_j)\le\frac{1+C}{j}.
\]
Letting $j\to\infty$ gives $\varepsilon\sup_M F\le0$, a contradiction.
Thus $F\le0$, proving \eqref{eq:gradient}.
\end{proof}

\subsection{From the gradient estimate to the classification}

\begin{proof}[Proof of Theorem~\ref{thm:main}]
For $n=1$, see \cite[Theorem~5.1]{halldorsson}.
Suppose $n\ge2$ and $\HH(p)=0$. Along any unit-speed geodesic
$\sigma$ starting at $p$, \eqref{eq:gradient} gives
\[
  \frac{d}{dt}|\HH(\sigma(t))|^2
      \le 2|H|\,|\nabla H|\le\frac{4}{\sqrt{3}}|\HH(\sigma(t))|^2.
\]
Thus $0\le e^{-4t/\sqrt3}|\HH(\sigma(t))|^2\le|\HH(p)|^2=0$ for $t\ge0$.
By completeness, $\HH\equiv0$, and \textup{(i)} follows from
\cite[proof of Theorem~1.1]{chengpeng}.

If $\HH$ is nowhere zero, then $N=\HH/|\HH|$ gives $H>0$.
For proper immersions, Theorem~\ref{class:immersed} gives the list of images.
To obtain the splitting for all immersions, we apply Theorem~\ref{class:split}.
Indeed, $N$ is parallel in the normal bundle, and
Lemma~\ref{lem:derivatives} gives the derivative bounds.
The spherical factor is a complete local isometry into
$\mathbb S^k(\sqrt k)$, hence a covering. In the curve case,
$S=|\HH|^2$ is nonconstant.

The covering assertions in \textup{(i)} and \textup{(ii)} follow from
completeness and the fundamental groups of the models. In \textup{(iii)},
if $X$ is proper, so is $\gamma$. Since $\gamma$ has bounded image
\cite[Theorem~5.1]{halldorsson}, its domain is compact, and the
classification of Abresch and Langer \cite{abresch1986normalized} applies.
\end{proof}

\section{The differential inequality for \texorpdfstring{$F$}{F} (Proposition~\ref{prop:comparison})}\label{sec:reduction}

We derive \eqref{eq:comparison} from \eqref{eq:general} on $\{F>0\}$, where Lemma~\ref{lem:traces} gives
\begin{equation}\label{eq:smallH}
     cH^2<|\nabla H|^2\le\frac{n+2}{3}|\nabla h|^2.
\end{equation}
Thus we may divide by $|\nabla H|$ even where $H=0$.

\subsection{The mixed terms}
We use \eqref{eq:pair} to estimate the third line of \eqref{eq:general}, where $\nabla c=\nabla q$.

\begin{lemma}\label{lem:mixed}
On $\{F>0\}$, we have
\begin{equation}\label{eq:mixed}
\begin{aligned}
 &|\Hess H|^2-c^2H^2-H\langle\nabla c,\nabla H\rangle\\
 &\qquad\ge-w\sqrt c\,|\nabla F|
             -wF\sqrt c\left|\nabla\log\frac{w}{c}\right|.
\end{aligned}
\end{equation}
\end{lemma}

\begin{proof}
Pair \eqref{eq:pair} with $cH\nabla H/|\nabla H|^2$. The last two terms
on the right give
\[
 \left\langle-\frac{|\nabla H|^2}{c}\nabla c-2cH\nabla H,
                     \frac{cH\nabla H}{|\nabla H|^2}\right\rangle
   =-H\langle\nabla c,\nabla H\rangle-2c^2H^2.
\]
For the first term, differentiating $|\nabla H|^2$ gives
\[
 \begin{aligned}
 \left\langle\nabla|\nabla H|^2,\frac{cH\nabla H}{|\nabla H|^2}\right\rangle
   &=\frac{2cH}{|\nabla H|^2}\Hess H(\nabla H,\nabla H)\\
   &\le 2c|H|\,|\Hess H|\le|\Hess H|^2+c^2H^2.
 \end{aligned}
\]
Combining the two contributions leaves $-c^2H^2$. By \eqref{eq:smallH},
the vector in the pairing has norm $c|H|/|\nabla H|\le\sqrt c$.
Thus, by Cauchy--Schwarz,
\[
\begin{aligned}[b]
 &|\Hess H|^2-c^2H^2-H\langle\nabla c,\nabla H\rangle\\
 &\quad\ge w\left\langle\nabla F+F\nabla\log\frac{w}{c},
                             \frac{cH\nabla H}{|\nabla H|^2}\right\rangle\\
 &\quad\ge-w\sqrt c\left(|\nabla F|+F\left|\nabla\log\frac{w}{c}\right|\right).
\end{aligned}\qedhere
\]
\end{proof}

\subsection{The curvature terms}
We show that the last line of \eqref{eq:general} is nonnegative.

\begin{lemma}\label{lem:curvature}
On $\{F>0\}$, we have
\[
    S|\nabla H|^2-|h(\nabla H,\cdot)|^2+\left(cq-\frac{1}{2}\cL c\right)H^2\ge0.
\]
\end{lemma}

\begin{proof}
In a principal frame, number the curvatures so that
$|\kappa_1|=\max_i|\kappa_i|$. By \eqref{eq:smallH},
\[
\begin{aligned}
 S|\nabla H|^2-|h(\nabla H,\cdot)|^2
   &=\sum_i(S-\kappa_i^2)(e_i(H))^2\\
   &\ge(S-\kappa_1^2)|\nabla H|^2\ge c(S-\kappa_1^2)H^2.
\end{aligned}
\]
By \eqref{eq:simons}, $-\cL c/2=|\nabla h|^2+qS$. Adding the remaining
term gives the lower bound
\[
 \big[|\nabla h|^2+c(S-\kappa_1^2)+(c+S)q\big]H^2.
\]
For $q\ge0$, this is nonnegative. For $q<0$, we must show that
the first two terms in brackets have sum at least $-(c+S)q$.  

Subtract $(H,0,\ldots,0)$ from $(\kappa_1,\ldots,\kappa_n)$.
The first component becomes $-\sum_{i=2}^n\kappa_i$.
The triangle inequality and Cauchy--Schwarz give
\[
\begin{aligned}
 \sqrt S
 &\le |H|+\left[\left(\sum_{i=2}^n\kappa_i\right)^2
                                 +\sum_{i=2}^n\kappa_i^2\right]^{1/2}\\
 &\le |H|+\sqrt{(n-1)(S-\kappa_1^2)+(S-\kappa_1^2)}\\
 &=|H|+\sqrt{n(S-\kappa_1^2)}.
\end{aligned}
\]
Multiply by $\sqrt c$ and use $\sqrt c\,|H|\le\sqrt{(n+2)/3}\,|\nabla h|$
from \eqref{eq:smallH}. By Cauchy--Schwarz,
\[
\begin{aligned}
 cS&\le\left(\sqrt{\frac{n+2}{3}}\,|\nabla h|
                       +\sqrt n\,\sqrt{c(S-\kappa_1^2)}\right)^2\\
   &\le\left(\frac{n+2}{3}+n\right)
                    \big[|\nabla h|^2+c(S-\kappa_1^2)\big].
\end{aligned}
\]
Since $1<S\le1+a$, we have $-q/S=1-1/S\le a/(1+a)$.
Using $3c\ge1-6a$ and $c+S=4/3-a$, we obtain
\[
\begin{aligned}
 &|\nabla h|^2+c(S-\kappa_1^2)+(c+S)q\\
 &\qquad\ge \frac{3cS}{4n+2}+\left(\frac{4}{3}-a\right)q\\
 &\qquad\ge\left[\frac{1-6a}{4n+2}-\frac{(4/3-a)a}{1+a}\right]S.
\end{aligned}
\]
Multiplying the bracket by $(4n+2)(1+a)$ and using $1=(23n+30)a/4$ gives
\[
\begin{aligned}[b]
 &(1-6a)(1+a)-(4n+2)\left(\frac{4}{3}-a\right)a\\
 &\quad=1-\frac{16n+23}{3}a+4(n-1)a^2\\
  &\quad=\frac{3(23n+30)-4(16n+23)}{12}a+4(n-1)a^2\\
  &\quad=\frac{5n-2}{12}a+4(n-1)a^2\ge0.
\end{aligned}\qedhere
\]
\end{proof}

\subsection{Completing the square}\label{sub:finishF}
In \eqref{eq:general}, we use \eqref{eq:mixed} for the third line and
Lemma~\ref{lem:curvature} for the fourth. Dividing by $w/2$ gives
\[
\begin{aligned}
 \cL F+\frac{2}{w}\langle\nabla w,\nabla F\rangle
    &\ge\left(4q-2c-\frac{\cL w}{w}\right)F\\
    &\quad-2\sqrt c\,|\nabla F|
         -2\sqrt c\,F\left|\nabla\log\frac{w}{c}\right|.
\end{aligned}
\]
As $\langle\nabla w,\nabla F\rangle/w\le|\nabla\log w|\,|\nabla F|$, it follows that
\begin{equation}\label{eq:quotient}
\begin{aligned}
 &\cL F+2\big(\sqrt c+|\nabla\log w|\big)|\nabla F|\\
 &\qquad\ge F\left(4q-2c-\frac{\cL w}{w}
                   -2\sqrt c\left|\nabla\log\frac{w}{c}\right|\right).
\end{aligned}
\end{equation}
 
\begin{proof}[Proof of Proposition~\ref{prop:comparison}]
To obtain \eqref{eq:lw}, we apply the product rule to $-V=w^2/c$. Thus
\[
\begin{aligned}
 -\cL V
   &=\frac{2w}{c}\cL w-\frac{w^2}{c^2}\cL c\\
   &\quad+\frac{2}{c}\left(|\nabla w|^2
           -\frac{2w}{c}\langle\nabla w,\nabla c\rangle
           +\frac{w^2}{c^2}|\nabla c|^2\right).
\end{aligned}
\]
Dividing by $2(-V)=2w^2/c$, we find
\[
\begin{aligned}
 -\frac{\cL V}{2(-V)}
 &=\frac{\cL w}{w}-\frac{\cL c}{2c}
    +\frac{|\nabla w|^2}{w^2}
    -2\frac{\langle\nabla w,\nabla c\rangle}{wc}
    +\frac{|\nabla c|^2}{c^2}\\
 &=\frac{\cL w}{w}-\frac{\cL c}{2c}
   +\left|\frac{\nabla w}{w}-\frac{\nabla c}{c}\right|^2.
\end{aligned}
\]
Solving for $-\cL w/w$ gives \eqref{eq:lw}. In \eqref{eq:quotient},
we can now complete the square,
\[
 \left|\nabla\log\frac{w}{c}\right|^2-2\sqrt c\left|\nabla\log\frac{w}{c}\right|
     =\left(\left|\nabla\log\frac{w}{c}\right|-\sqrt c\right)^2-c\ge-c.
\]
This changes $4q-2c$ to $4q-3c$. Differentiating $w^2=-cV$ gives
\[
   2\nabla\log w=\frac{\nabla c}{c}+\frac{\nabla V}{V}.
\]
By Lemma~\ref{lem:derivatives}, $|\nabla c|\le2|h|\,|\nabla h|$ is bounded.
Since $|\nabla V|$ is bounded and $c,-V$ are bounded away from zero,
we can choose $C$ so that
\[
  2\big(\sqrt c+|\nabla\log w|\big)
    \le 2\sqrt c+\frac{|\nabla c|}{c}+\frac{|\nabla V|}{-V}\le C.
\]
Thus, on $\{F>0\}$, we have
\[
 \cL F+C|\nabla F|\ge
    F\left(4q-3c-\frac{\cL c}{2c}+\frac{\cL V}{2(-V)}\right).
\]
Since $c=q+1/3-a$, we have by \eqref{eq:simons}
\[
  4q-3c=q-1+3a=3a-S,\qquad
   -\frac{\cL c}{2c}=\frac{|\nabla h|^2}{c}+\frac{qS}{c}.
\]
Substituting, we can write the lower bound as
\[
  \frac{F}{-V}\left[\frac{1}{2}\cL V-
        \left(3a-S+\frac{qS}{c}\right)V\right]
      +\frac{F}{c}|\nabla h|^2.
\]
Dropping the nonnegative last term gives \eqref{eq:comparison}.
\end{proof}

\section{Construction of \texorpdfstring{$V$}{V} (Proposition~\ref{prop:construction})}\label{sec:construction}

We use \eqref{eq:lv} first to bound $\sup_M V$, then to prove \eqref{eq:construction} on $\{|\nabla H|^2>cH^2\}$.

\subsection{The maximum principle for \texorpdfstring{$V$}{V}}

To use \eqref{eq:traceseq}, we need $|\nabla^2 h|^2$ in $\cL V/2$.
Combining the identity of Lei, Xu, and Xu \cite[\S2]{leixuxu}
with the estimate of Ding and Xin \cite[\S4]{ding2014rigidity} and
using $(3+\sqrt{17})/2<25/7$, we obtain
\begin{equation}\label{eq:lp}
  \frac{1}{2}\cL |\nabla h|^2
       \ge |\nabla^2 h|^2+\left(2-\frac{25}{7}S\right)|\nabla h|^2-\frac{3}{2}|\nabla S|^2.
\end{equation}

We therefore consider $V=|\nabla h|^2-\phi(q)$ and choose $\phi$
to cancel the term in $|\nabla S|^2$ in \eqref{eq:lp}.
By \eqref{eq:simons}, $-\cL q/2=|\nabla h|^2+qS$. Since
$|\nabla q|^2=|\nabla S|^2$, the chain rule gives
\[
    -\frac{1}{2}\cL\phi(q)
       =\phi'(q)(|\nabla h|^2+qS)-\frac{\phi''(q)}{2}|\nabla S|^2.
\]
Adding \eqref{eq:lp}, we obtain
\[
\begin{aligned}
 \frac{1}{2}\cL V
  \ge{}&|\nabla^2 h|^2+\left(2-\frac{25}{7}S+\phi'(q)\right)|\nabla h|^2\\
       &+\phi'(q)qS-\frac{3+\phi''(q)}{2}|\nabla S|^2.
\end{aligned}
\]
We take $\phi''=-3$ to cancel the last term. To offset the value
$-\beta a$ of the linear term $\beta q$ at $q=-a$, we add a constant
of the form $\alpha a$. Thus we write
\begin{equation}\label{eq:Vdef}
   \phi(q)=\alpha a+\beta q-\frac{3}{2}q^2,\qquad
   V=|\nabla h|^2-\phi(q),
\end{equation}
with $\beta\ge3$, so that $\phi'(q)=\beta-3q\ge0$ on $[-a,1]$. Substituting $q=1-S$ gives
\[
 2-\frac{25}{7}S+\phi'(q)
  =2-\frac{25}{7}S+\beta-3(1-S)
  =\beta-1-\frac{4}{7}S.
\]
Hence
\begin{equation}\label{eq:lv}
   \frac{1}{2}\cL V\ge|\nabla^2 h|^2+
     \left(\beta-1-\frac{4}{7}S\right)|\nabla h|^2
      +(\beta-3q)qS.
\end{equation}

We leave $\alpha$ and $\beta$ free until Section~\ref{sub:coeff}, where we make the following bound negative.

\begin{lemma}\label{lem:upper}
For $\alpha\in\R$ and $\beta\ge3$, we have
\begin{equation}\label{eq:Vupper}
   \sup_M V\le a\left(\beta+\frac{3a}{2}
      +\frac{(\beta+3a)(1+a)}{\beta-1-\frac{4}{7}(1+a)}-\alpha\right).
\end{equation}
\end{lemma}

\begin{proof}
For $q\ge0$, $(\beta-3q)qS\ge0$. For $-a\le q<0$,
\[
  0\le(\beta-3q)(-q)S\le(\beta+3a)a(1+a).
\]
Dropping $|\nabla^2h|^2$ in \eqref{eq:lv} and using $S\le1+a$, we get
\[
  \frac{1}{2}\cL V+(\beta+3a)a(1+a)
     \ge\left(\beta-1-\frac{4}{7}(1+a)\right)|\nabla h|^2.
\]
The coefficient is positive since $\beta\ge3$ and $a\le1/19$.
By \eqref{eq:Vdef} and Lemma~\ref{lem:derivatives}, $V$ is bounded.
Applying Theorem~\ref{thm:CP} to $V$ on $M$, we obtain points $p_j$ with
\[
   V(p_j)>\sup_M V-\frac{1}{j},\qquad
   \cL V(p_j)\le\frac{1}{j}.
\]
Since $\phi$ is nondecreasing and $q\ge-a$, at these points we have
\[
  |\nabla h|^2(p_j)=V(p_j)+\phi(q(p_j))
       \ge V(p_j)+\phi(-a)>\sup_M V-\frac{1}{j}+\phi(-a).
\]
Substituting this lower bound and using $\cL V(p_j)\le1/j$, we obtain
\[
 \left(\beta-1-\frac{4}{7}(1+a)\right)
   \left(\sup_M V-\frac{1}{j}+\phi(-a)\right)
      \le\frac{1}{2j}+(\beta+3a)a(1+a).
\]
Letting $j\to\infty$ and dividing by the positive coefficient gives
\[
 \sup_M V+\phi(-a)
       \le \frac{(\beta+3a)a(1+a)}{\beta-1-\frac{4}{7}(1+a)}.
\]
Now $\phi(-a)=\alpha a-\beta a-3a^2/2$, which yields \eqref{eq:Vupper}.
\end{proof}

For the gradient bound in Proposition~\ref{prop:construction}, differentiate \eqref{eq:Vdef} to obtain
\begin{equation}\label{eq:dV}
 |\nabla V|\le(\beta-3q)|\nabla S|+2|\nabla h|\,|\nabla^2 h|,
 \qquad |\nabla S|\le2|h|\,|\nabla h|.
\end{equation}
Thus $|\nabla V|$ is bounded by Lemma~\ref{lem:derivatives}.

\subsection{The lower bound in (\ref{eq:construction})}\label{sub:bracket}

We return to \eqref{eq:lv}, keeping $|\nabla^2 h|^2$ for Lemma~\ref{lem:tracebound}.
Subtract $(3a-S+qS/c)V$ from both sides. Since $V=|\nabla h|^2-\phi(q)$,
the coefficient of $|\nabla h|^2$ becomes
\begin{equation}\label{eq:B}
  \begin{aligned}
    B&=\beta-1-\frac{4}{7}S-\left(3a-S+\frac{qS}{c}\right)\\
     &=\beta-1+\frac{3}{7}S-3a-\frac{qS}{c}.
  \end{aligned}
\end{equation}
This coefficient is positive. Indeed, $c-q=1/3-a>0$, so
\[
    B=\beta-1-\frac{4}{7}S-3a+\frac{c-q}{c}S
      \ge2-\frac{4}{7}(1+a)-3a>0.
\]
The remaining terms are $qS\phi'(q)+(3a-S+qS/c)\phi(q)$.
The terms in $\beta qS$ cancel because
\[
\begin{aligned}
 qS\phi'(q)-S\phi(q)
   &=S\left[\beta q-3q^2-\left(\alpha a+\beta q-\frac{3}{2}q^2\right)\right]\\
   &=-\alpha aS-\frac{3}{2}Sq^2.
\end{aligned}
\]
Since $-3Sq^2/2=(qS/c)(-3cq/2)$, this gives
\begin{equation}\label{eq:split}
\begin{aligned}
 \frac{1}{2}\cL V-\left(3a-S+\frac{qS}{c}\right)V
  &\ge|\nabla^2 h|^2+B|\nabla h|^2\\
  &\quad+3a\phi(q)-\alpha aS
              +\frac{qS}{c}\left(\phi(q)-\frac{3}{2}cq\right).
\end{aligned}
\end{equation}
At $q=0$, the second line of \eqref{eq:split} is $3\alpha a^2-\alpha a$.
To offset $-\alpha a$, we use both estimates in \eqref{eq:traceseq} to bound
the first line from below by a multiple of $S^3$.

\begin{lemma}\label{lem:tracebound}
On $\{|\nabla H|^2>cH^2\}$, we have
\begin{equation}\label{eq:CS}
  3S^3\le\left(2n+\frac{(n+2)S^2}{cB}\right)
              \left(|\nabla^2 h|^2+B|\nabla h|^2\right).
\end{equation}
\end{lemma}

\begin{proof}
By \eqref{eq:smallH}, $\sqrt{3c}\,|H|\le\sqrt{n+2}\,|\nabla h|$.
Thus the second estimate in \eqref{eq:traceseq} gives
\[
\begin{aligned}
 \sqrt{3}\,S^{3/2}
 &\le\sqrt{3}\,S|H|+\sqrt{2n}\,|\nabla^2 h|\\
 &\le S\sqrt{\frac{n+2}{c}}\,|\nabla h|+\sqrt{2n}\,|\nabla^2 h|\\
 &= S\sqrt{\frac{n+2}{cB}}\,\sqrt B\,|\nabla h|
                      +\sqrt{2n}\,|\nabla^2 h|.
\end{aligned}
\]
Applying Cauchy--Schwarz to the last line gives \eqref{eq:CS}, since
the squares of the two coefficients sum to $(n+2)S^2/(cB)+2n$.
\end{proof}

\subsection{Choosing the coefficients}\label{sub:coeff}

Lemma~\ref{lem:tracebound} suggests using $\alpha a S^3$ to cancel $-\alpha aS$
at $q=0$, where $S^3=S=1$. Adding and subtracting $\alpha aS^3$ in \eqref{eq:split} gives
\begin{equation}\label{eq:decomp}
\begin{aligned}
 \frac{1}{2}\cL V-\left(3a-S+\frac{qS}{c}\right)V
    &\ge\big(|\nabla^2 h|^2+B|\nabla h|^2-\alpha aS^3\big)\\
  &\quad+3a\phi(q)+\alpha a(S^3-S)\\
  &\quad+\frac{qS}{c}\left(\phi(q)-\frac{3}{2}cq\right).
\end{aligned}
\end{equation}
In Sections~\ref{sub:weights} and~\ref{sub:left}, we estimate the first line of
\eqref{eq:decomp} and the last two, respectively. Increasing $\alpha$ lowers
the bound in \eqref{eq:Vupper} but increases $\alpha aS^3$ in the first line.
To determine $\alpha/\beta$, we substitute $S=1-q$ in the second line and obtain
\begin{equation}\label{eq:poly}
\begin{aligned}
  3a\phi(q)+\alpha a(S^3-S)
   &=3a\left(\alpha a+\beta q-\frac{3}{2}q^2\right)
            +\alpha a(-2q+3q^2-q^3)\\
   &=3\alpha a^2+(3\beta-2\alpha)aq
                  +a\left[\alpha(3-q)-\frac{9}{2}\right]q^2.
\end{aligned}
\end{equation}
Since $q$ can have either sign, we cancel the linear term by taking
$2\alpha=3\beta$. Then $\alpha-\beta=\beta/2$. For the bound in
\eqref{eq:Vupper} to be negative, we need
\[
 \frac{\beta}{2}>
 \frac{3a}{2}+\frac{(\beta+3a)(1+a)}{\beta-1-\frac{4}{7}(1+a)}
 >\frac{\beta}{\beta-11/7}.
\]
In the middle fraction, the numerator exceeds $\beta$ and the denominator
is less than $\beta-11/7$. Comparing the outer terms gives $\beta-11/7>2$,
or $\beta>25/7$. We take the smallest such integer, $\beta=4$, so $\alpha=6$,
and check the sign of the bound in \eqref{eq:Vupper}.

\begin{lemma}\label{lem:negativeV}
For $\alpha=6$ and $\beta=4$, we have
\[
     \sup_M V\le-\frac{a}{38}.
\]
\end{lemma}

\begin{proof}
Since $a\le1/19<1/6$, we have
\[
  3-\frac{4}{7}(1+a)\ge3-\frac{4}{7}\cdot\frac{7}{6}=\frac{7}{3},
  \qquad (4+3a)(1+a)=4+7a+3a^2\le4+8a.
\]
Consequently, Lemma~\ref{lem:upper} gives
\[
\begin{aligned}
 \sup_M V
   &\le a\left(\frac{3a}{2}+\frac{(4+3a)(1+a)}{3-\frac{4}{7}(1+a)}-2\right)\\
   &\le a\left(\frac{3a}{2}+\frac{3}{7}(4+8a)-2\right)
     =-\frac{a}{14}(4-69a).
\end{aligned}
\]
The assertion follows since $4-69a\ge4-69/19=7/19$.
\end{proof}

\subsection{The derivative terms in (\ref{eq:decomp})}\label{sub:weights}

Fix $\alpha=6$ and $\beta=4$. By Lemma~\ref{lem:negativeV}, it remains
to prove \eqref{eq:construction}. We use \eqref{eq:CS} to show that
the first line of \eqref{eq:decomp} is nonnegative.

\begin{lemma}\label{lem:weighted}
On $\{|\nabla H|^2>cH^2\}$, we have
\[
     |\nabla^2 h|^2+B|\nabla h|^2\ge6aS^3.
\]
\end{lemma}

\begin{proof}
By Lemma~\ref{lem:tracebound}, it suffices to show that the coefficient in
\eqref{eq:CS} satisfies
\begin{equation}\label{eq:require}
   2n+\frac{(n+2)S^2}{cB}\le\frac{3}{6a}=\frac{1}{2a}.
\end{equation}
Subtracting $2n$ from the right-hand side gives
\[
   \frac{1}{2a}-2n=\frac{23n+30}{8}-2n
                  =\frac{7}{8}(n+2)+2.
\]
Thus \eqref{eq:require} is equivalent to
\begin{equation}\label{eq:ratio}
  \frac{S^2}{cB}-\frac{7}{8}\le\frac{2}{n+2}.
\end{equation}

To prove \eqref{eq:ratio}, we maximize $S^2/(cB)$ on $[-a,1]$.
The numerator $(1-q)^2$ is largest at $q=-a$. For the denominator, \eqref{eq:B} gives
\[
\begin{aligned}
  7cB&=(21+3S-21a)c-7qS\\
      &=(24-21a-3q)\left(q+\frac{1}{3}-a\right)-7q(1-q)\\
      &=8-31a+21a^2+(16-18a)q+4q^2\\
      &=8-47a+43a^2+(16-26a)(q+a)+4(q+a)^2.
\end{aligned}
\]
Since $16-26a>0$ and $q+a\ge0$, the minimum also occurs at $q=-a$.
In particular, $7cB\ge8-47a+43a^2>0$. Hence
\[
\begin{aligned}
 \frac{S^2}{cB}-\frac{7}{8}
   &\le\frac{7(1+a)^2}{8-47a+43a^2}-\frac{7}{8}\\
   &=\frac{7\big[8(1+a)^2-(8-47a+43a^2)\big]}{8(8-47a+43a^2)}
     =\frac{7a(63-35a)}{8(8-47a+43a^2)}.
\end{aligned}
\]
Comparing the last fraction with $2/(n+2)$, we need to show that
\[
      \frac{7}{2}(n+2)a(63-35a)\le 8(8-47a+43a^2).
\]
Using $(23n+30)a=4$ and $n\ge2$, we have
\[
 \begin{aligned}
 \frac{7}{2}(n+2)a
   &=1-\left(\frac{23n+30}{4}-\frac{7}{2}(n+2)\right)a\\
   &=1-\left(5+\frac{9}{4}(n-2)\right)a\le1-5a.
 \end{aligned}
\]
Since $63-35a>0$, the comparison follows from
\[
 8(8-47a+43a^2)-(1-5a)(63-35a)
     =1-26a+169a^2=(1-13a)^2\ge0.
\]
This proves \eqref{eq:ratio}, hence \eqref{eq:require}. Substitution in \eqref{eq:CS} gives
\[
   3S^3\le\frac{1}{2a}\big(|\nabla^2h|^2+B|\nabla h|^2\big).\qedhere
\]
\end{proof}

\subsection{The last two lines of (\ref{eq:decomp})}\label{sub:left}

For $\alpha=6$ and $\beta=4$, the linear term in \eqref{eq:poly}
vanishes. Since $q\le1$, the second line of \eqref{eq:decomp} satisfies
\begin{equation}\label{eq:positive}
\begin{aligned}
  3a\phi(q)+6a(S^3-S)
    &=18a^2+a\left[6(3-q)-\frac{9}{2}\right]q^2\\
    &=18a^2+3a\left(\frac{9}{2}-2q\right)q^2\ge18a^2.
\end{aligned}
\end{equation}
The last line of \eqref{eq:decomp} can be negative for $q<0$.
To prove \eqref{eq:construction}, we show that its negative part is less than $18a^2$.

\begin{lemma}\label{lem:remainder}
For $-a\le q\le1$, we have
\[
      \frac{qS}{c}\left(\phi(q)-\frac{3}{2}cq\right)\ge-15a^2.
\]
\end{lemma}

\begin{proof}
Substituting $\phi(q)=6a+4q-3q^2/2$ and $c=q+1/3-a$, we find
\[
\begin{aligned}
    q\left(\phi(q)-\frac{3}{2}cq\right)
    &=6aq+\left(4-\frac{3}{2}q-\frac{3}{2}c\right)q^2\\
    &=6aq+\left(\frac{7}{2}-3q+\frac{3}{2}a\right)q^2.
\end{aligned}
\]
If $0\le q\le1$, then $7/2-3q\ge1/2$ and both terms are nonnegative.
If $-a\le q<0$, the coefficient of $q^2$ exceeds $3$, so the
right-hand side is at least
\[
     6aq+3q^2=3(q+a)^2-3a^2\ge-3a^2.
\]
To bound the factor $S/c$, we use $q\ge-a$ and $a\le1/19$. Then
\[
   5c-S=\frac{2}{3}-5a+6q\ge\frac{2}{3}-11a>0.
\]
Since $0\le S/c<5$, we conclude that
\[
  \frac{qS}{c}\left(\phi(q)-\frac{3}{2}cq\right)
       \ge -3a^2\,\frac{S}{c}\ge-15a^2.\qedhere
\]
\end{proof}

\begin{proof}[Proof of Proposition~\ref{prop:construction}]
Take $V=|\nabla h|^2-6a-4q+3q^2/2$.
By Lemma~\ref{lem:derivatives} and \eqref{eq:dV}, both $V$ and
$|\nabla V|$ are bounded. Lemma~\ref{lem:negativeV} gives
$\sup_M V\le-a/38$.

On $\{|\nabla H|^2>cH^2\}$, Lemma~\ref{lem:weighted} makes the first line of \eqref{eq:decomp}
nonnegative. By \eqref{eq:positive}, the second line is at least $18a^2$.
Lemma~\ref{lem:remainder} bounds the last line from below by $-15a^2$. Hence
\[
 \begin{aligned}
 \frac{1}{2}\cL V-\left(3a-S+\frac{qS}{c}\right)V
   &\ge 3a\phi(q)+6a(S^3-S)
        +\frac{qS}{c}\left(\phi(q)-\frac{3}{2}cq\right)\\
   &\ge18a^2-15a^2=3a^2.
 \end{aligned}
\]
Thus \eqref{eq:construction} holds with $\delta=3a^2$.

Since $\phi$ is increasing on $[-a,1]$, we also have
\[
 \frac{a}{38}\le -V
   =6a+4q-\frac{3}{2}q^2-|\nabla h|^2
   \le\phi(1)=6a+\frac{5}{2}.
\]
The lower bound gives $w^2=-cV\ge ca/38$ on $M$. The upper bound
and \eqref{eq:comparison} now give the differential inequality in \eqref{eq:target}.
Indeed, on $\{F>0\}$, we have
\[
  \cL F+C|\nabla F|\ge\frac{3a^2}{-V}F
    \ge\frac{3a^2}{6a+5/2}F.\qedhere
\]
\end{proof}

\needspace{14\baselineskip}
\appendix
\setlength{\jot}{3.8pt}
\setlength{\abovedisplayskip}{9pt plus 2pt minus 2pt}
\setlength{\belowdisplayskip}{9pt plus 2pt minus 2pt}
\setlength{\abovedisplayshortskip}{6pt plus 2pt minus 1.5pt}
\setlength{\belowdisplayshortskip}{9pt plus 2pt minus 2pt}
\section{Examples in codimension two}\label{app:examples}

Every model in \cite[Problem~4.2]{lizhao2026rigidity} lies in a
linear $(n+1)$-plane. We show that the examples in
Remark~\ref{rem:codimension} span $\R^{n+2}$.

\begin{proposition}\label{prop:examples}
For every $n\ge2$ and $\delta>0$, there is a complete properly
immersed self-shrinker $X\colon M^n\to\R^{n+2}$ with
\[
    |\HH|>0,\qquad 1<\max_M S<1+\delta.
\]
Its image spans $\R^{n+2}$ and its volume growth is at most Euclidean.
At each point, there is a tangent two-plane of negative sectional curvature.
\end{proposition}

\begin{proof}
We first construct the surface. For an integer $m\ge2$, rescale the
Lee--Wang immersion \cite[Proposition~2.1]{leewang} with parameters
$(m,1)$ by $\sqrt{(m-1)/m}$ to match \eqref{eq:shrinker}.
The resulting immersion $X\colon\R\times\mathbb S^1\to\mathbb C^2$ is
\begin{equation}\label{eq:lee}
    X(u,\theta)=\sqrt{\frac{m-1}{m}}\,
       \left(\cosh u\,e^{im\theta},i\sqrt m\,\sinh u\,e^{-i\theta}\right).
\end{equation}
Differentiating \eqref{eq:lee} gives
\[
\begin{aligned}
 X_u&=\sqrt{\frac{m-1}{m}}\,
     \left(\sinh u\,e^{im\theta},i\sqrt m\,\cosh u\,e^{-i\theta}\right),\\
 X_\theta&=\sqrt{\frac{m-1}{m}}\,
     \left(im\cosh u\,e^{im\theta},\sqrt m\,\sinh u\,e^{-i\theta}\right).
\end{aligned}
\]
Since $\langle iX_u,X_\theta\rangle=0$, the immersion is Lagrangian.
Set $E=m\cosh^2u+\sinh^2u$. Taking real inner products gives
\[
    \langle X_u,X_\theta\rangle=0,\qquad
    |X_u|^2=\frac{m-1}{m}E,\qquad |X_\theta|^2=(m-1)E.
\]
Since $\cosh^2u+m\sinh^2u=E-m+1$, we have
\begin{equation}\label{eq:leemetric}
    g=\frac{m-1}{m}E(du^2+m\,d\theta^2),\qquad
    |X|^2=\frac{m-1}{m}(E-m+1).
\end{equation}
Since $E=m+(m+1)\sinh^2u\ge m$, the metric dominates a complete
product metric. Also, $|X|\to\infty$ as $|u|\to\infty$, so $X$ is proper.

Differentiating once more, we obtain $X_{uu}=X$ and
\[
 X_{\theta\theta}
   =\sqrt{\frac{m-1}{m}}\left(-m^2\cosh u\,e^{im\theta},
                          -i\sqrt m\,\sinh u\,e^{-i\theta}\right).
\]
In the local conformal coordinates $(u,\sqrt m\,\theta)$ of
\eqref{eq:leemetric}, the flat Laplacian is
$\partial_u^2+m^{-1}\partial_\theta^2$. Thus
\[
\begin{aligned}
   \HH=\Delta_g X
    &=\frac{m}{(m-1)E}\left(X_{uu}+\frac{1}{m}X_{\theta\theta}\right)\\
    &=\frac{mX+X_{\theta\theta}}{(m-1)E}\\
    &=\frac{1}{E}\sqrt{\frac{m-1}{m}}\,
         \left(-m\cosh u\,e^{im\theta},
                    i\sqrt m\,\sinh u\,e^{-i\theta}\right).
\end{aligned}
\]
Adding $X$ and using $E-m=(m+1)\sinh^2u$ and
$E+1=(m+1)\cosh^2u$, we find
\[
\begin{aligned}
 \HH+X&=\frac{1}{E}\sqrt{\frac{m-1}{m}}
    \left((E-m)\cosh u\,e^{im\theta},
          i\sqrt m\,(E+1)\sinh u\,e^{-i\theta}\right)\\
 &=\frac{(m+1)\sinh u\cosh u}{E}\,X_u.
\end{aligned}
\]
Taking normal components gives $\HH=-X^\perp$. Moreover,
\[
    |\HH|^2
       =\frac{m-1}{mE^2}\left(m^2\cosh^2u+m\sinh^2u\right)
       =\frac{m-1}{E}>0.
\]

To compute the Gauss curvature, we first note that
\[
\begin{aligned}
 (E')^2&=4(m+1)^2\sinh^2u\cosh^2u=4(E-m)(E+1),\\
  E''&=2(m+1)(1+2\sinh^2u)=4E-2(m-1),\\
 EE''-(E')^2&=E\big(4E-2(m-1)\big)-4(E-m)(E+1)\\
            &=2(m-1)E+4m.
\end{aligned}
\]
Since $E$ depends only on $u$, the conformal curvature formula gives
\[
\begin{aligned}
  K&=-\frac{1}{2}\Delta_g\log\left(\frac{m-1}{m}E\right)
      =-\frac{m}{2(m-1)E}\frac{d^2}{du^2}\log E\\
   &=-\frac{m}{2(m-1)E^3}\big(EE''-(E')^2\big)
      =-\frac{m\big((m-1)E+2m\big)}{(m-1)E^3}<0.
\end{aligned}
\]
For an orthonormal frame $e_1,e_2$ on the surface, the Gauss equation gives
\[
 2K=2\langle h_{11},h_{22}\rangle-2|h_{12}|^2
     =|h_{11}+h_{22}|^2-\sum_{i,j=1}^{2}|h_{ij}|^2=|\HH|^2-S,
\]
where $h_{ij}=h(e_i,e_j)$ are normal vectors. Consequently,
\[
   S=|\HH|^2-2K
            =\frac{m-1}{E}+\frac{2m}{E^2}
                               +\frac{4m^2}{(m-1)E^3}.
\]
Each term decreases with $E$, which is minimal at $u=0$. Hence
\[
   \max S=\frac{m-1}{m}+\frac{2}{m}+\frac{4}{m(m-1)}
                 =1+\frac{m+3}{m(m-1)}.
\]
Choose $m$ so that $(m+3)/(m(m-1))<\delta$.
As $\theta$ varies, $X(0,\theta)$ spans the first complex line,
while $X(u,\theta)-X(-u,\theta)$ spans the second for any fixed
$u\ne0$. Thus the image spans $\mathbb C^2$.

For $n>2$, take the product with $\R^{n-2}$. The resulting immersion
is complete and proper, and its image spans $\R^{n+2}$.
The Euclidean factor contributes neither to $\HH$ nor to $h$,
so the self-shrinker equation and the bounds on $|\HH|$ and $S$ are
unchanged. The plane tangent to the surface factor has negative
sectional curvature. In all dimensions, the volume bound follows
from Ding and Xin
\cite[Theorem~1.1]{dingxinvolume}.
\end{proof}

\section*{Declarations}

\noindent\textbf{Generative AI use.}
The authors used ChatGPT (OpenAI 6.3 Astra) to correct grammatical errors
and improve the readability of the manuscript.
The idea behind the gradient estimate for the mean curvature is due
to the authors. Their original argument gave a gap of order $n^{-2}$.
With the assistance of ChatGPT, the authors refined the numerical
estimates by using $w$ as the denominator in \eqref{eq:test}, improving
the gap to $\frac{4}{23n+30}$. The authors have verified the mathematical
arguments and take full responsibility for the final manuscript.

\medskip

\noindent\textbf{Conflict of interest.}
The authors declare no conflict of interest.

\medskip

\noindent\textbf{Data availability.}
No datasets were generated or analyzed in this study.

\needspace{13\baselineskip}
\renewcommand{\bibliofont}{\small\linespread{1.11}\selectfont}

\end{document}